\documentclass[11pt,a4paper]{article}
\usepackage[a4paper,margin=1in]{geometry}
\usepackage[T1]{fontenc}
\usepackage{lmodern}
\usepackage{amsmath,amssymb,amsthm,mathtools}
\usepackage{microtype,booktabs,indentfirst}
\usepackage{mathrsfs}
\usepackage{xcolor}
\usepackage[colorlinks=true,linkcolor=blue,citecolor=blue,urlcolor=blue]{hyperref}

\allowdisplaybreaks[2]

\numberwithin{equation}{section}
\newtheorem{theorem}{Theorem}[section]
\newtheorem{proposition}[theorem]{Proposition}
\newtheorem{lemma}[theorem]{Lemma}
\newtheorem{corollary}[theorem]{Corollary}

\theoremstyle{definition}
\newtheorem{definition}{Definition}[section]

\title{An isoperimetric inequality for the first Robin eigenvalue with a negative boundary parameter}

\author{
	Lan Zhao\thanks{Corresponding author. School of Mathematical Sciences,
		Dalian University of Technology, Dalian 116024, P.R. China.
		Email: zhaolan@mail.dlut.edu.cn.}}
	
\date{}

\begin{document}
\maketitle
\begin{abstract}
For every dimension $d\ge 2$ and $\alpha<0$, we prove the ball uniquely maximises the first
Robin eigenvalue among bounded Lipschitz open sets under a fixed perimeter constraint, up to translation. Moreover, we obtain an explicit lower bound for
the eigenvalue deficit in terms of the volume deficit. The same estimate
holds for the relaxed Robin problem on sets of finite perimeter and
positive finite volume. Under $P(E)\le c$, every maximiser coincides
almost everywhere with a ball of perimeter $c$.
\end{abstract}



\section{Introduction}\label{sec:intro}
\paragraph{Background and motivation.}

The study of spectral shape optimization is a classical topic in spectral geometry. Its
origin goes back to the classical isoperimetric problem, in which the ball minimizes
boundary area among sets of fixed volume. In \emph{The Theory of Sound}, Rayleigh
proposed a spectral analogue by investigating whether the disk has the lowest
fundamental frequency among membranes of fixed area with a fixed boundary
\cite{Rayleigh}. In mathematical terms, this is a minimization problem for the first
Dirichlet eigenvalue of the Laplacian. The problem is simple to state, but the
conjecture was proved almost half a century later. In the 1920s, Faber and Krahn
established the planar result, and subsequently Krahn extended it to higher dimensions
\cite{Faber,Krahn,Krahn1926}. Since then, spectral geometry has developed into an active mathematical field, where numerous interesting problems arise and some are settled.

In the Neumann case, Szeg\H{o}
and Weinberger showed that the ball maximizes the first positive eigenvalue among
connected domains of fixed volume, first in the simply connected planar setting and then
in arbitrary dimension \cite{BB,Henrot}. Moreover, the Robin condition, \(\partial_\nu u+\alpha u=0\), is more challenging. In particular, the Robin boundary condition links the two preceding settings. On the one hand, \(\alpha=0\) gives the Neumann problem; on the other hand, the eigenvalues converge to the corresponding Dirichlet eigenvalues as \(\alpha\to+\infty\) \cite{BFK}.

For positive $\alpha$, Bossel proved the planar Robin analogue of the
Faber--Krahn inequality \cite{Bossel}. Subsequently, Daners extended it to higher
dimensions \cite{DanersFK}. In 1977, Bareket~\cite{Bareket} conjectured that, for each $\alpha<0$,
the disk maximises the first Robin eigenvalue among bounded simply
connected planar domains of fixed area with piecewise smooth boundary. From the perspective of mathematical elegance, it is natural to ask
whether the disk, which minimises perimeter at fixed area, also
maximises the first Robin eigenvalue at fixed area when $\alpha<0$.
For general domains, however, Freitas and Krej\v{c}i\v{r}\'{i}k~\cite{FK}
showed that, in every dimension $d\ge2$, a spherical shell can have
a larger first Robin eigenvalue than the ball of the same volume
when $\alpha$ is sufficiently negative. This was the first known example of an isoperimetric problem for the
first eigenvalue of the Laplacian in which the ball fails to be optimal! 

Since then, for a planar $C^2$ domain, Antunes, Freitas and
Krej\v{c}i\v{r}\'{i}k~\cite[Theorem~2]{AFK} showed that the disk of the
same perimeter maximises the first Robin eigenvalue with a negative boundary parameter. In \cite{AFK}, they proposed the comparison in arbitrary dimension as
Conjecture~4 of~\cite{AFK}. The problem in higher dimensions also appears
as Open Problem~4.35 in Bucur, Freitas and Kennedy~\cite{BFK}.
Subsequently, Bucur, Ferone, Nitsch and Trombetti~\cite{BFNT}
proved the result for convex sets in every dimension and extended it to
Lipschitz domains obtained by removing closed interior sets from a convex
domain. Vikulova~\cite{Vik} treated certain smooth nonconvex domains,
including a class of domains of revolution in dimension three.
For convex domains, quantitative estimates were obtained by Cito and
La Manna~\cite{CL} and by Amato, Gentile and Masiello~\cite{AGM}.
Nevertheless, dropping the convexity assumption remains an open problem, even in dimension three \cite[Section 5.4, Open Problem 4]{Krej}. Our main result is as follows.

\paragraph{Main result.}
Let $d\ge2$, and let $\Omega\subset\mathbb R^d$ be a nonempty bounded
open set with Lipschitz boundary. We write $P\left(\Omega\right)$ for its perimeter
and $|\Omega|$ for its volume. The quantity $P\left(\Omega\right)$ includes the
areas of all boundary components. We denote by \(B_R\) the ball centered at the origin with radius R, and let $\omega_d=|B_1|, s_d=|\mathbb S^{d-1}|=d\omega_d$. For $\alpha<0$, we study the Robin problem
\begin{equation}\label{main-equation}
	\begin{cases}
		-\Delta u=\lambda u &\text{in }\Omega,\\
		\partial_\nu u+\alpha u=0 &\text{on }\partial\Omega.
	\end{cases}
\end{equation}
Here $\Delta$ is the Euclidean Laplacian, $\nu$ is the outward unit normal and
$\partial_\nu$ denotes differentiation in that direction. The boundary condition models
heat exchange and elastic support in physics. It is well known that the spectrum of
\eqref{main-equation} is discrete and consists of isolated eigenvalues of finite
multiplicity tending to $+\infty$,
\[
\lambda_1^{\alpha}\left(\Omega\right)\le\lambda_2^{\alpha}\left(\Omega\right)\le\cdots\le\lambda_n^{\alpha}\left(\Omega\right)\le\cdots,
\]
where the eigenvalues are counted with multiplicity. The variational characterization of the lowest Robin eigenvalue is
\begin{equation*}
 \lambda_1^{\alpha}\left(\Omega\right)
 =\inf_{\substack{w\in H^1\left(\Omega\right)\\w\ne0}}
 \frac{\displaystyle\int_\Omega|\nabla w|^2\,\mathrm{d}x
            +\alpha\int_{\partial\Omega}|w|^2\,\mathrm{d}S}
      {\displaystyle\int_\Omega |w|^2\,\mathrm{d}x}.
\end{equation*}
Here $w$ in the boundary integral denotes the Sobolev trace. The
constant test function gives
$\lambda_1^{\alpha}\left(\Omega\right)\le \alpha P\left(\Omega\right)/|\Omega|<0$. The main theorem in this paper is following.

\begin{theorem}\label{thm:main}
Let \(d\ge 2\), \(\alpha<0\), and let \(\Omega\subset\mathbb R^d\) be a nonempty bounded Lipschitz open set. Choose \(R>0\) such that \(P(B_R)=P(\Omega)\). Write \(\lambda_1^\alpha(B_R)=-k^2\) with \(k>0\), and let \(u(r)\) denote the first positive radial eigenfunction on \(B_R\) normalised by \(u(R)=1\). Then
\begin{equation}\label{eq:quantitative}
 \lambda_1^{\alpha}\left(B_R\right)-\lambda_1^{\alpha}\left(\Omega\right)
 \ge \left(k^2-\alpha^2\right)u\left(0\right)^2
        \left(\frac{|B_R|}{|\Omega|}-1\right).
\end{equation}
The coefficient $\left(k^2-\alpha^2\right)u\left(0\right)^2$ is strictly positive. In particular,
$\lambda_1^{\alpha}\left(\Omega\right)\le\lambda_1^{\alpha}\left(B_R\right)$, with equality if and
only if $\Omega$ is a translate of $B_R$.
\end{theorem}

Theorem~\ref{thm:main} assumes that $\Omega$ is a bounded open set
with Lipschitz boundary. Our proof also applies to measurable sets
of finite perimeter and positive finite volume, giving the same
quantitative estimate when the Robin boundary integral is taken over
the reduced boundary. This extension allows us to answer a question
of Bucur, Ferone, Nitsch and Trombetti. In~\cite[Proposition~4.1]{BFNT},
they proved that the relaxed first Robin eigenvalue has a maximiser
under the constraint $P(E)\le c$ and then asked whether the constraint
is saturated. Corollary~\ref{cor:relaxed-perimeter} shows that every
maximiser satisfies $P(E)=c$ and coincides, up to a set of measure
zero, with a translate of the ball of perimeter $c$.

\paragraph{Difficulties, strategy and contributions.}
For a convex domain $\Omega$, Bucur, Ferone, Nitsch and Trombetti~\cite{BFNT}
construct a trial function from the radial eigenfunction of the ball
by replacing the distance to the boundary of the ball with the distance
to $\partial\Omega$. To estimate its energy, they use the
Aleksandrov--Fenchel inequality for the convex inner parallel sets
$\Omega_t$ and show that their perimeters are bounded above by those
of the corresponding inner parallel balls. However, for a nonconvex domain, the sets $\Omega_t$ may fail to be convex. Hence the perimeter comparison
itself can fail. For example, if
$\Omega=\left\{x\in\mathbb R^2:r<|x|<R\right\}$, then
\[
P\left(\Omega_t\right)
=2\pi\left(r+t\right)+2\pi\left(R-t\right)
=P\left(\Omega\right)
\qquad\text{for }0<t<\frac{R-r}{2}.
\]
Thus the total perimeter of the annulus remains constant as $t$ increases,
whereas the perimeter of the disk with the same initial perimeter
decreases by $2\pi t$. This motivates the use of an enclosure of least
perimeter in the proof below.

For a general domain $\Omega$, we use its strictly outward minimising hull
$\Omega^*$, an enclosure of least perimeter. Huisken and Ilmanen~\cite{HI} used this hull in their study of weak inverse mean curvature flow, and Fogagnolo and Mazzieri~\cite{FM} later showed that it has the largest volume among all enclosures of $\Omega$ with least perimeter. A capacitary Brunn--Minkowski
inequality allows us to compare the perimeters of the inner parallel
sets of $\Omega^*$ with those of a ball. Thus, we use the distance to
$\partial \Omega^*$ and the radial eigenfunction of the ball to construct a
trial function on $\Omega$. The coarea formula controls its energy on
$\Omega^*$, while the minimality of $P\left(\Omega^*\right)$ controls the Robin
boundary term when the trial function is restricted to $\Omega$.
Finally, the Rayleigh quotient then gives the desired inequality.

Our main contribution is to resolve Conjecture~4 of Antunes, Freitas
and Krej\v{c}i\v{r}\'{i}k~\cite{AFK}. More precisely, we prove that,
in every dimension $d\ge 2$ and for every $\alpha<0$, the ball uniquely
maximises the first Robin eigenvalue, up to translation, among bounded
Lipschitz open sets of prescribed perimeter. This includes nonconvex
domains and domains with holes, with all boundary components counted
in the perimeter. We also obtain an explicit lower bound for the
eigenvalue deficit in terms of the volume deficit relative to the ball
of the same perimeter. Corollary~\ref{cor:relaxed-perimeter} extends
this estimate to the relaxed Robin problem on sets of finite perimeter
and positive finite volume. Under the constraint $P(E)\le c$, every
maximiser coincides, up to a set of measure zero, with a translate of
the ball of perimeter $c$. In particular, every maximiser satisfies
$P(E)=c$, answering the question raised by Bucur, Ferone, Nitsch and
Trombetti after Proposition~4.1 in~\cite{BFNT}.

\paragraph{The organization of the paper.} The paper is organized as follows.
Section~\ref{sec:hull} presents preliminaries and results required for the proof of the main theorem.
Section~\ref{sec:transfer} proves Theorem~\ref{thm:main}.

\section{Preliminaries}\label{sec:hull}

In this section, we introduce the notation and prove several lemmas
used in the proof of the main results. We first recall some notions
from geometric measure theory and study the inner parallel sets of
a minimising hull. We then establish the spectral estimates needed
for the first Robin eigenfunction on a ball.

\subsection{Perimeter and minimising hulls}

\emph{Gradients and distributional derivatives.}
Let $U\subseteq\mathbb R^d$ be open. At a point $x\in U$ where a
real-valued function $w$ is differentiable, its gradient is the vector
$\nabla w(x)=(\partial_1 w(x),\ldots,\partial_d w(x))$.
For $w\in L^1_{\mathrm{loc}}(U)$, the distributional partial
derivative $D_iw$ is defined by
\[
 \langle D_iw,\phi\rangle=-\int_U w\,\partial_i\phi\,\mathrm dx
 \qquad \phi\in C_c^\infty(U).
\]
The vector $Dw=(D_1w,\ldots,D_dw)$ is the distributional derivative.
If each $D_iw$ is represented by a function $g_i\in L^1_{\mathrm{loc}}(U)$,
meaning that $\langle D_iw,\phi\rangle=\int_U g_i\phi\,\mathrm dx$
for every such $\phi$, then $g=(g_1,\ldots,g_d)$ is the weak gradient
of $w$, also denoted by $\nabla w$. For a locally Lipschitz function,
the classical gradient exists almost everywhere and coincides with
the weak gradient.

\medskip
\emph{Functions of bounded variation.}
We recall the notation used below for functions of bounded variation
\cite{AFP}. A function
$w\in L^1(U)$ belongs to $BV(U)$ if its distributional derivative $Dw$
is a finite vector-valued Radon measure on $U$. It is characterised by
\[
 \int_U \varphi\cdot\mathrm dDw
 =-\int_U w\,\operatorname{div}\varphi\,\mathrm dx
 \qquad\text{for every }\varphi\in C_c^1(U;\mathbb R^d).
\]
For $w\in W^{1,1}(U)$, this gives $Dw=\nabla w\,\mathrm dx$, where
$\nabla w$ denotes the weak gradient. More generally, for $w\in BV(U)$ the decomposition of $Dw$ with
respect to Lebesgue measure reads
\[
 Dw=\nabla w\,\mathrm dx+D^s w,
\]
where $\nabla w$ denotes the density of the absolutely continuous part
and $D^s w$ is singular with respect to Lebesgue measure. This density
is a weak gradient on $U$ precisely when $D^s w=0$. For example, the
characteristic function of a Lipschitz domain has zero gradient almost
everywhere, while its distributional derivative records the jump
across the boundary, as described below.

For a finite vector measure $\mu$, its total variation $|\mu|$ is the
positive measure defined on Borel sets $A\subseteq U$.
Thus $|Dw|(A)$ is the total variation of $w$ on $A$.
If $\mu=g\,\mathrm d\sigma$ for a positive measure $\sigma$, then
$|\mu|=|g|\,\mathrm d\sigma$. Two vector measures $\mu_1$ and $\mu_2$
are mutually singular if their total variations are concentrated on
disjoint Borel sets. In that case,
$|\mu_1+\mu_2|=|\mu_1|+|\mu_2|$.

\medskip
\emph{Perimeter and the coarea formula.}
For a measurable set $E$, let $\mathbf 1_E$ denote its characteristic
function. Its perimeter in $U$ is
\[
 P(E;U)=\sup\left\{\int_E\operatorname{div}\varphi\,\mathrm dx:
 \varphi\in C_c^1(U;\mathbb R^d),\ |\varphi|\le1\right\}.
\]
If this
quantity is finite, $E$ has finite perimeter in $U$ and
$P(E;U)=|D\mathbf 1_E|(U)$. We write $P(E)=P(E;\mathbb R^d)$.
For a bounded Lipschitz open set $E$, the divergence theorem gives
\[
 D\mathbf 1_E=-\nu_E\,\mathrm dS,\qquad
 P(E)=\int_{\partial E}\mathrm dS,
\]
where $\nu_E$ is the outward unit normal and $\mathrm dS$ denotes
surface measure on $\partial E$.

{
For a set $E$ of finite perimeter, its reduced boundary $\partial^*E$
consists of those $x\in\operatorname{supp}|D\mathbf 1_E|$ for which
\[
 \nu_E(x)=-\lim_{r\rightarrow0}
 \frac{D\mathbf 1_E(B_r(x))}{|D\mathbf 1_E|(B_r(x))}
\]
exists and has length one. This vector is the measure theoretic outward
unit normal. By the structure theorem for sets of finite perimeter
\cite{AFP}, for every Borel set $A\subseteq\mathbb R^d$,
\[
 D\mathbf 1_E(A)=-\int_{A\cap\partial^*E}\nu_E\,\mathrm d\mathcal H^{d-1},
 \qquad |D\mathbf 1_E|(A)=\mathcal H^{d-1}(A\cap\partial^*E).
\]
}

We also use two identities for $BV$ functions. For $w\in BV(U)$ and a
bounded Lipschitz function $g$ on $U$, the product rule gives
\[
 D(gw)=g\,Dw+w\nabla g\,\mathrm dx.
\]
In addition, by the coarea formula \cite[Theorem~3.40]{AFP}, we have
\begin{equation}\label{eq:bv-coarea}
 |Dw|(U)=\int_{-\infty}^{\infty}P(\{x\in U:w(x)>s\};U)\,\mathrm ds.
\end{equation}
In particular, these sets have finite perimeter in $U$ for almost
every $s$. If $0\le w\le1$, the integral reduces to $0<s<1$.

\medskip
\emph{Strictly outward minimising hull.}
The measure theoretic interior of $E$ is the set of its points of Lebesgue density one,
\[
 E^{\left(1\right)}
 =\left\{x\in\mathbb R^d:
 \lim_{r\rightarrow0}\frac{\left|E\cap B_r\left(x\right)\right|}
 {\left|B_r\left(x\right)\right|}=1\right\}.
\]
In the following definitions \cite{FM}, inclusion between finite perimeter sets is
understood up to sets of measure zero.

\begin{definition}[Outward and strictly outward minimising sets]
A bounded set $E$ of finite
perimeter is \emph{outward minimising} if $P(E)\le P(F)$ for every
bounded set $F$ of finite perimeter containing $E$. It is
\emph{strictly outward minimising} if, in addition, equality
$P(F)=P(E)$ implies $|F\setminus E|=0$ for every such $F$.
\end{definition}

\begin{definition}[Least area problem with obstacle]
Let $\Omega$ be a bounded set of finite perimeter. A bounded set $E$
of finite perimeter containing $\Omega$ solves the \emph{least area
problem with obstacle $\Omega$} if
\[
 P(E)=\inf\{P(F): F\text{ is bounded and has finite perimeter},
                  \ |\Omega\setminus F|=0\}.
\]
A solution is called a \emph{maximal volume solution} if it has the largest volume among all solutions.
\end{definition}

\begin{definition}[Strictly outward minimising hull]
Let $\Omega$ be a bounded open set of finite perimeter. If $E$ has
least volume among the bounded strictly outward minimising sets
containing $\Omega$, then $E^{(1)}$ is the \emph{strictly outward
minimising hull} of $\Omega$, denoted by $\Omega^*$.
\end{definition}

By \cite[Theorem~1.1]{FM}, every bounded Lipschitz open set
$\Omega\subset\mathbb R^d$ has a bounded open strictly outward minimising
hull $\Omega^*$. This hull is a maximal volume solution to the least
area problem with obstacle $\Omega$. In particular,
\begin{equation}\label{eq:hull-minimality}
 P(\Omega^*)=\min\{P(F):F\text{ is bounded and has finite perimeter},
                       \ |\Omega\setminus F|=0\}\le P(\Omega).
\end{equation}
Moreover, $\Omega\subseteq\Omega^*$ pointwise, since $\Omega$ is open
and each of its points has density one in the hull.

Next, we define the globally Lipschitz function $\delta\left(x\right)$ and its positive superlevel sets by
\[
 \delta\left(x\right)=\operatorname{dist}\left(x,(\Omega^*)^c\right),\qquad
 \Omega_t^*=\left\{x:\delta\left(x\right)>t\right\},\qquad t\ge0.
\]
In particular $\delta=0$ on $(\Omega^*)^c$ and $\Omega_0^*=\Omega^*$. In addition, we have
$$
|\delta(x)-\delta(y)|\le |x-y|.
$$ 
Indeed, for any $x,y\in\mathbb R^d$ and $z\in (\Omega^*)^c$, the triangle inequality gives $\delta(y)\leq \lvert y-z\rvert
\leq \lvert x-y\rvert+\lvert x-z\rvert$. Taking the infimum over $z\in (\Omega^*)^c$, we obtain $\delta(y)-\delta(x)\leq \lvert x-y\rvert$. Interchanging $x$ and $y$ yields the reverse bound, and hence $\left|\delta(x)-\delta(y)\right|\leq \lvert x-y\rvert$. We also set
$$
A\left(t\right)=P\left(\Omega_t^*\right),\qquad
R_*=\left(P\left(\Omega^*\right)/s_d\right)^{1/\left(d-1\right)}
$$
Thus $P(\Omega^*)=P(B_{R_*})$.

\begin{lemma}\label{lem:hull-erosion}
Every $\Omega_t^*$, $t>0$, has finite perimeter and is outward minimising.
Consequently $A$ is nonincreasing and $A\left(t\right)\le P\left(\Omega^*\right)$.
Moreover, $|\nabla \delta|=1$ almost everywhere in $\Omega^*$ and
$|\left\{\delta=t\right\}|=0$ for each $t>0$.
\end{lemma}

\begin{proof}
By Theorem~3.14 of Evans and Gariepy~\cite{EG} and its proof with obvious changes, we obtain
$\left|\nabla\delta\right|=1$ almost everywhere in $\Omega^*$ and
$\left|\left\{\delta=t\right\}\right|=0$ for every $t>0$. Now we fix $t>0$. Since $x+z\in \Omega^*$ if and only if $x\in \Omega^*-z$, we have
\[
\left\{x\in\mathbb R^d:\delta\left(x\right)\geq t\right\}
=\left\{x\in\mathbb R^d:B_t\left(x\right)\subseteq \Omega^*\right\}
=\bigcap_{z\in B_t\left(0\right)}\left(\Omega^*-z\right).
\]
Choose a countable dense subset $Q$ of $B_t\left(0\right)$ and set $F=\cap_{q\in Q}\left(\Omega^*-q\right)$. Then each translate $\Omega^*-q$ is strictly outward minimising. By the countable intersection property in \cite[Proposition~2.17]{FM}, $F$ has finite perimeter and is outward minimising.
It remains to show that $F$ coincides with $\Omega_t^*$ up to a set of measure zero. The preceding identity gives $\left\{\delta\geq t\right\}\subseteq F$.
For the reverse inclusion up to a set of measure zero, we define
\[
h\left(z\right)
=\int_F \mathbf 1_{(\Omega^*)^c}\left(x+z\right)\,\mathrm{d}x.
\]
For every $q\in Q$, we have $F\subseteq \Omega^*-q$, and hence $h\left(q\right)=0$.
It is easy to see that $h$ is continuous. By density of $Q$, $h$ vanishes throughout
$B_t\left(0\right)$. Fubini's theorem therefore gives
\[
0=\int_{B_t\left(0\right)}h\left(z\right)\,\mathrm{d}z
=\int_F\left|B_t\left(x\right)\setminus \Omega^*\right|\,\mathrm{d}x.
\]
Thus $\left|B_t\left(x\right)\setminus \Omega^*\right|=0$ for almost every
$x\in F$. For each such $x$ and every $y\in B_t\left(x\right)$, every
sufficiently small ball centred at $y$ lies in $B_t\left(x\right)$.
It follows that $y$ is a point of density one of $\Omega^*$. Since $\Omega^*=(\Omega^*)^{(1)}$,
we obtain $B_t\left(x\right)\subseteq \Omega^*$, and hence $\delta\left(x\right)\geq t$.
Consequently, $F$ agrees with $\left\{\delta\geq t\right\}$ up to a set
of measure zero. As $\left|\left\{\delta=t\right\}\right|=0$, the same
holds for $F$ and $\Omega_t^*$. Therefore $\Omega_t^*$ has finite perimeter and is
outward minimising. Finally $\Omega_t^*\subset \Omega_s^*\subset \Omega^*$ for $0<s<t$, so outward minimality
gives $A\left(t\right)\le A\left(s\right)\le P\left(\Omega^*\right)$.
\end{proof}

Applying the coarea formula to the distance function $\delta$, we may express integrals over $\Omega^*$ in terms of the perimeters of its inner parallel sets. We now state this result and outline its proof.

\begin{lemma}\label{lem:hull-superharmonic}
For every bounded Borel function $h$ on $\left[0,\infty\right)$,
\begin{equation}\label{eq:hull-weighted-coarea}
 \int_{\Omega^*} h\left(\delta\left(x\right)\right)\,\mathrm{d}x=\int_0^\infty h\left(t\right)A\left(t\right)\,\mathrm{d}t .
\end{equation}
\end{lemma}

\begin{proof}
For \eqref{eq:hull-weighted-coarea}, we apply the local coarea formula~\cite[Theorem~3.40]{AFP} to $\delta$
with weight $h\left(\delta\right)$. Since
$\left|\nabla\delta\right|=1$ almost everywhere in $\Omega^*$ and the
perimeter measure of $\Omega_t^*$ is concentrated on
$\left\{\delta=t\right\}$ for $t>0$, we obtain~\eqref{eq:hull-weighted-coarea}.
\end{proof}

\subsection{The radial eigenfunction on the ball}\label{sec:ball}

\begin{lemma}\label{lemma:ball}
With the notation of Theorem~\ref{thm:main}, $u$ is strictly increasing on
$\left(0,R\right]$, $u\left(0\right)>0$, and $k>-\alpha$. In addition, we have
\begin{equation}\label{k2-alpha2}
	\left(k^2-\alpha^2\right)|B_R|\le -\alpha P\left(B_R\right),
\end{equation}
\begin{equation}
	0\le \frac{u'\left(r\right)}{u\left(r\right)}\le -\alpha \qquad 0\le r\le R,
	\label{eq:ball-log-bound}
\end{equation}
\begin{equation}
	\int_{B_R}\left(|\nabla u|^2+k^2u^2\right)\,\mathrm{d}x=-\alpha P\left(B_R\right).
	\label{eq:ball-energy}
\end{equation}
\end{lemma}

\begin{proof}
Let $\nu=(d-2)/2$. Here we slightly abuse notation, as $\nu$ previously denoted the outward unit normal to the boundary. By~\cite[Section~2]{AFK},
the positive radial eigenfunction satisfies
\[
u\left(r\right)=C r^{-\nu}I_\nu\left(kr\right),
\qquad
\frac{u'\left(r\right)}{u\left(r\right)}
=k\frac{I_{\nu+1}\left(kr\right)}{I_\nu\left(kr\right)}
\qquad 0<r\le R,
\]
where $C>0$ is chosen so that $u\left(R\right)=1$ and $I_\nu$
denotes the modified Bessel function of the first kind of order $\nu$.
The expansion at the origin gives $u\left(0\right)>0$ and
$u'\left(0\right)=0$. Since $\nu\ge0$, the ratio
$I_{\nu+1}/I_\nu$ is strictly increasing and takes values in
$\left(0,1\right)$ by~\cite[Proposition~12]{YZ}.
Thus $u$ is strictly increasing, and the Robin boundary condition gives
\[
0<\frac{u'\left(r\right)}{u\left(r\right)}
\le \frac{u'\left(R\right)}{u\left(R\right)}
=-\alpha<k
\qquad 0<r\le R.
\]

By direct calculation, we have 
$$
\Delta\log u=\operatorname{div}\left(u^{-1}\nabla u\right)=k^2-\left|\nabla\log u\right|^2.
$$
On $\partial B_R$, the Robin condition $\partial_\nu u+\alpha u=0$
gives $\nabla\log u\cdot\nu=\frac{\partial_\nu u}{u}=-\alpha$. By the divergence theorem, we obtain
\begin{align*}
	\int_{B_R}\Delta\log u\,\mathrm{d}x
	=\int_{\partial B_R}\nabla\log u\cdot\nu\,\mathrm{d}S
	=-\alpha P\left(B_R\right).
\end{align*}
Integrating the pointwise identity for $\Delta\log u$ therefore yields
\[
-\alpha P\left(B_R\right)
=k^2\left|B_R\right|
-\int_{B_R}\left|\nabla\log u\right|^2\,\mathrm{d}x.
\]
For $r=|x|>0$, we have
$\left|\nabla\log u\left(x\right)\right|
=\frac{u'\left(r\right)}{u\left(r\right)}
\le -\alpha$. Inserting this into the above identity we obtain $\left(k^2-\alpha^2\right)|B_R|\le -\alpha P\left(B_R\right)$. Finally, integration by parts and $u\left(R\right)=1$ give \eqref{eq:ball-energy}.
\end{proof}

\subsection{The inner parallel perimeter estimate}\label{sec:inner}

For convex domains, Bucur, Ferone, Nitsch and Trombetti~\cite{BFNT}
used an upper bound for the perimeters of inner parallel sets to
estimate the energy of a trial function. For a nonconvex domain
$\Omega$, this bound may fail, as the annulus example in the
introduction shows. We therefore establish the corresponding estimate
for the inner parallel sets of the strictly outward minimising hull
$\Omega^*$ and compare them with those of the ball having the same
perimeter as $\Omega^*$. The proof combines the
Brunn--Minkowski inequality for $p$-capacity with the limit as
$p\rightarrow1$. We use this comparison in the next section to estimate
the energy of the trial function.

\begin{proposition}\label{prop:inner}
For every $t\ge0$,
\begin{equation}\label{eq:sharp-inner-perimeter}
 P\left(\Omega_t^*\right)\le s_d \left(R_*-t\right)_+^{d-1},
 \qquad \left(r\right)_+=\max\left\{r,0\right\}.
\end{equation}
In particular, $\delta\left(x\right)\le R_*$ for every $x$. Equality in
\eqref{eq:sharp-inner-perimeter} holds at every level if $\Omega^*$ is a ball.
\end{proposition}

\begin{proof}
We fix $t>0$ such that $\Omega_t^*\ne\varnothing$, and let $0<s<t$.
Then we can choose smooth bounded open sets $U$ and $V$ such that
\[
\overline{\Omega_t^*}\subset U,\qquad
\overline U+\overline B_s\subset V,\qquad
\overline V\subset \Omega^*,
\]
where $+$ denotes Minkowski addition. Since $\operatorname{dist}(\overline{\Omega_t^*},(\Omega^*)^c)\ge t>s$, $U$ and $V$ exist by smooth outer approximation.

For $1<p<d$, let $\operatorname{cap}_p$ denote $p$-capacity in $\mathbb R^d$. By monotonicity of capacity and the
Brunn--Minkowski inequality of Akman~\cite[Theorem~A(a)]{Akman},
\begin{align*}
	\operatorname{cap}_p(\overline V)^{1/(d-p)}
	\ge
	\operatorname{cap}_p
	(\overline U+\overline B_s)^{1/(d-p)}
	\ge
	\operatorname{cap}_p(\overline U)^{1/(d-p)}
	+\operatorname{cap}_p(\overline B_s)^{1/(d-p)}.
\end{align*}
For a smooth bounded open set $W$, denote its strictly outward
minimising hull by $W^*$. By Fogagnolo and Mazzieri~\cite[Theorem~1.2]{FM},
\[
\lim_{p\rightarrow1}\operatorname{cap}_p(\overline W)
=P\left(W^*\right).
\]
Applying this limit to $V$, $U$ and $B_s$, and using the fact that
a ball is its own strictly outward minimising hull, we obtain
\[
P\left(V^*\right)^{1/(d-1)}
\ge P\left(U^*\right)^{1/(d-1)}
+P\left(B_s\right)^{1/(d-1)}.
\]

It remains to compare these hulls with $\Omega_t^*$ and $\Omega^*$.
Since $U^*$ contains $\Omega_t^*$ and $\Omega_t^*$ is outward minimising by
Lemma~\ref{lem:hull-erosion}, we have $P\left(\Omega_t^*\right)\le P\left(U^*\right)$.
Moreover, $\Omega^*$ contains $V$ and is therefore admissible in the
perimeter minimisation that defines $P\left(V^*\right)$. Hence
$P\left(V^*\right)\le P\left(\Omega^*\right)$. Combining these inequalities
and using $P\left(B_s\right)=s_d s^{d-1}$ gives
\[
P\left(\Omega_t^*\right)^{1/(d-1)}+s_d^{1/(d-1)}s
\le P\left(\Omega^*\right)^{1/(d-1)}
=s_d^{1/(d-1)}R_*.
\]
Letting $s\rightarrow t$, we conclude that
\[
P\left(\Omega_t^*\right)^{1/(d-1)}
\le s_d^{1/(d-1)}\left(R_*-t\right).
\]

Whenever $\Omega_t^*$ is nonempty, it is open and has positive volume,
so the isoperimetric inequality gives $P\left(\Omega_t^*\right)>0$.
The last estimate then implies $t<R_*$. Then we can get
\eqref{eq:sharp-inner-perimeter} upon raising both sides to the
power $d-1$. If $\Omega_t^*$ is empty, the estimate is immediate.
At $t=0$ it follows from the definition of $R_*$.
In particular, $\Omega_{R_*}^*$ is empty, so $\delta\left(x\right)\le R_*$
for every $x$. Finally, if $\Omega^*$ is a ball, then for $0\le t<R_*$
its inner parallel set is a concentric ball of radius $R_*-t$.
Thus equality holds at every depth.	
\end{proof}

\section{Proof of Theorem~\ref{thm:main}}\label{sec:transfer}
In this section, we give the proof of Theorem~\ref{thm:main}. Let
$$
\theta=\frac{P\left(\Omega^*\right)}{P\left(\Omega\right)}.
$$
It is easy to see that
$0<\theta\le1$. Recalling the definition of $R_*$, we see that $R_*\le R$ and $R_*^{d-1}=\theta R^{d-1}$.
For every $t>0$, Proposition~\ref{prop:inner} gives
\begin{align}
 P\left(\Omega_t^*\right)
 \le s_d R_*^{d-1}\left(1-t/R_*\right)_+^{d-1}
 \le \theta s_d R^{d-1}\left(1-t/R\right)_+^{d-1}
  =\theta s_d\left(R-t\right)_+^{d-1}.
 \label{eq:tr-profile}
\end{align}
Using the notation of Theorem~\ref{thm:main}, we write
\begin{equation}\label{eq:tr-c}
 m_0=u\left(0\right),\qquad C_{\alpha,R}=\left(k^2-\alpha^2\right)m_0^2>0 .
\end{equation}
For $t\ge0$ and $x\in\mathbb R^d$, let
\[
 f\left(t\right)=u\left(\left(R-t\right)_+\right),\qquad v\left(x\right)=f\left(\delta\left(x\right)\right),\qquad
 G\left(t\right)=f'\left(t\right)^2+k^2 f\left(t\right)^2 .
\]
Here $f'\left(t\right)=-u'\left(R-t\right)$ on $\left(0,R\right)$ and $f'\left(t\right)=0$ on $\left(R,\infty\right)$.
Since $u'\left(0\right)=0$, the two derivatives coincide at $t=R$. The functions
$f$ and $v$ are Lipschitz. By monotonicity, $m_0\le v\le1$ and $v=1$ on $(\Omega^*)^c$. In particular, $v|_{\Omega}$ is a nonzero test function on $\Omega$ belonging to $H^1\left(\Omega\right)$. For a measurable $U\subset \Omega^*$, we define
\[
 I\left(U\right)=\int_U\left(|\nabla v|^2+k^2v^2\right)\,\mathrm{d}x .
\]

\begin{lemma}\label{lem:tr-hullenergy}
Under the above notation, we have the following inequality.
\begin{equation}\label{eq:tr-hullenergy}
 -\alpha P\left(\Omega^*\right)-I\left(\Omega^*\right)\ge C_{\alpha,R}\left(\theta|B_R|-|\Omega^*|\right).
\end{equation}
\end{lemma}

\begin{proof}
We have $|\nabla \delta|=1$ almost everywhere in $\Omega^*$, so the chain rule
gives $|\nabla v|^2=f'\left(\delta\right)^2$ almost everywhere there. For any
nonnegative bounded Borel function $h$, \eqref{eq:hull-weighted-coarea}
gives
\begin{equation*}
 \int_{\Omega^*} h\left(\delta\right)\,\mathrm{d}x
 =\int_{\Omega^*} h\left(\delta\right)|\nabla \delta|\,\mathrm{d}x
 =\int_0^R h\left(t\right)P\left(\Omega_t^*\right)\,\mathrm{d}t .
\end{equation*}
Setting \(h=G\) and \(h=1\), respectively, we obtain
\begin{equation}\label{eq:hull-coarea-identities}
I\left(\Omega^*\right)=\int_0^R G\left(t\right)P\left(\Omega_t^*\right)\,\mathrm{d}t,\qquad
|\Omega^*|=\int_0^R P\left(\Omega_t^*\right)\,\mathrm{d}t.	
\end{equation}
On the ball, via \eqref{eq:ball-energy} and the change of variable \(r=R-t\), we can get
\begin{equation}\label{lemma4.1-BR}
-\alpha P\left(B_R\right)=\int_0^R G\left(t\right)s_d\left(R-t\right)^{d-1}\,\mathrm{d}t,\qquad
|B_R|=\int_0^R s_d\left(R-t\right)^{d-1}\,\mathrm{d}t.	
\end{equation}
Let $J\left(t\right)=\theta s_d\left(R-t\right)^{d-1}-P\left(\Omega_t^*\right)$ for $0<t<R$.
By~\eqref{eq:tr-profile}, $J\ge0$ almost everywhere.
Moreover, $G\ge k^2m_0^2\ge C_{\alpha,R}$. Multiplying \eqref{lemma4.1-BR} by \(\theta\), then subtracting \eqref{eq:hull-coarea-identities} and integrating, we obtain
\[
 -\alpha P\left(\Omega^*\right)-I\left(\Omega^*\right)=\int_0^R G\left(t\right)J\left(t\right)\,\mathrm{d}t
 \ge C_{\alpha,R}\int_0^R J\left(t\right)\,\mathrm{d}t=C_{\alpha,R}\left(\theta|B_R|-|\Omega^*|\right).
\]
\end{proof}

To estimate the Rayleigh quotient on $\Omega$, we also need to control
the Robin boundary term on $\partial\Omega$. Since $\alpha<0$, this
requires a lower bound for $\int_{\partial\Omega}v^2\,\mathrm dS$.
The following lemma gives such a bound in terms of the perimeters of
$\Omega$ and $\Omega^*$ and the variation of $v^2$ on
$\Omega^*\setminus\Omega$.

\begin{lemma}\label{lem:tr-weight}
The test function $v$ satisfies
\begin{equation}\label{eq:tr-weight}
 P\left(\Omega^*\right)+m_0^2\left(P\left(\Omega\right)-P\left(\Omega^*\right)\right)
 \le\int_{\partial\Omega}v^2\,\mathrm{d}S
    +\int_{\Omega^*\setminus\Omega}|\nabla(v^2)|\,\mathrm{d}x .
\end{equation}
\end{lemma}

\begin{proof}
We define the auxiliary function 
$$
Z(x):=1-v(x)^2+v(x)^2\mathbf{1}_\Omega =
\begin{cases}
	1,        & x\in\Omega,\\
	1-v(x)^2, & x\in \Omega^*\setminus\Omega,\\
	0,        & x\in (\Omega^*)^c.
\end{cases}
$$
Hence $Z(x)$ is compactly
supported and $0\le Z\le1$. The product rule for a Lipschitz
multiplier and a $BV$ function gives its distributional
derivative as the vector measure
\[
 DZ=-\left(1-\mathbf{1}_\Omega\right)\nabla(v^2)\,\mathrm{d}x
        +v^2D\mathbf{1}_\Omega .
\]
This also proves that $Z\in BV(\mathbb R^d)$.
The first measure is absolutely continuous with respect to Lebesgue
measure. The second is concentrated on $\partial\Omega$ and equals
$-v^2\nu_\Omega\,\mathrm{d}S$, since $\Omega$ is Lipschitz.
Since the two measures are mutually singular, the total variation of their sum equals the sum of their total variations. As $v=1$ on $(\Omega^*)^c$, its gradient vanishes almost everywhere
on $(\Omega^*)^c$. We conclude that
\begin{equation}\label{eq:tr-tv}
 |DZ|(\mathbb R^d)=\int_{\Omega^*\setminus\Omega}|\nabla(v^2)|\,\mathrm{d}x
                     +\int_{\partial\Omega}v^2\,\mathrm{d}S .
\end{equation}

On the other hand, since $Z=1$ on $\Omega$ and $Z=0$ outside $\Omega^*$, we have
\[
\Omega\subseteq\left\{Z>s\right\}\subseteq \Omega^*
\qquad \text{for every }0<s<1.
\]
The coarea formula~\eqref{eq:bv-coarea} gives
\[
\int_0^1 P(\{Z>s\})\,\mathrm{d}s=|DZ|(\mathbb R^d)<\infty.
\]
Hence $\{Z>s\}$ has finite perimeter for almost every $s\in(0,1)$. For each such $s$, the
perimeter characterisation~\eqref{eq:hull-minimality} gives
\[
P\left(\left\{Z>s\right\}\right)\ge P\left(\Omega^*\right).
\]
Moreover, $Z=1-v^2\le 1-m_0^2$ on $\Omega^*\setminus\Omega$, so
$\left\{Z>s\right\}=\Omega$ whenever $1-m_0^2<s<1$. Therefore, we have
\begin{align*}
 |DZ|(\mathbb R^d)
 &=\int_0^1 P\left(\left\{Z>s\right\}\right)\,\mathrm{d}s\\
 &\ge \int_0^{1-m_0^2}P\left(\Omega^*\right)\,\mathrm{d}s
       +\int_{1-m_0^2}^1 P\left(\Omega\right)\,\mathrm{d}s\\
 &=\left(1-m_0^2\right)P\left(\Omega^*\right)+m_0^2P\left(\Omega\right).
\end{align*}
Combining this inequality with~\eqref{eq:tr-tv} proves the claim.
\end{proof}

\begin{proof}[Proof of Theorem~\ref{thm:main}]
Since $v>0$, the identity $|\nabla\left(v^2\right)|=2v|\nabla v|$ gives
almost everywhere
\[
 |\nabla v|^2+k^2v^2+\alpha|\nabla(v^2)|
 =(|\nabla v|+\alpha v)^2+(k^2-\alpha^2)v^2\ge C_{\alpha,R} .
\]
Integration over $\Omega^*\setminus\Omega$ yields
\begin{equation}\label{eq:tr-loss}
 I\left(\Omega^*\setminus\Omega\right)+\alpha\int_{\Omega^*\setminus\Omega}|\nabla(v^2)|\,\mathrm{d}x
 \ge C_{\alpha,R}\left(|\Omega^*|-|\Omega|\right).
\end{equation}
Multiplying \eqref{eq:tr-weight} by \(-\alpha>0\), subtracting \(I(\Omega)\), and then using \(I(\Omega)=I(\Omega^*)-I(\Omega^*\setminus\Omega)\), we obtain
\begin{align*}
 -\alpha\int_{\partial\Omega}v^2\,\mathrm{d}S-I\left(\Omega\right)
 &\ge -\alpha P\left(\Omega^*\right)-I\left(\Omega^*\right)-\alpha m_0^2\left(P\left(\Omega\right)-P\left(\Omega^*\right)\right)\\
 &\quad+ I\left(\Omega^*\setminus\Omega\right)
          +\alpha\int_{\Omega^*\setminus\Omega}|\nabla(v^2)|\,\mathrm{d}x .
\end{align*}
Applying~\eqref{eq:tr-hullenergy} and~\eqref{eq:tr-loss} and using
$P\left(\Omega\right)-P\left(\Omega^*\right)=\left(1-\theta\right)P\left(B_R\right)$, we get
\begin{align*}
 -\alpha\int_{\partial\Omega}v^2\,\mathrm{d}S-I\left(\Omega\right)
 &\ge C_{\alpha,R}\left(\theta|B_R|-|\Omega^*|\right)
         +C_{\alpha,R}\left(|\Omega^*|-|\Omega|\right)
         -\alpha m_0^2\left(1-\theta\right)P\left(B_R\right)\\
 &=C_{\alpha,R}\left(\theta|B_R|-|\Omega|\right)
         -\alpha m_0^2\left(1-\theta\right)P\left(B_R\right).
\end{align*}
By \eqref{k2-alpha2}, we have $-\alpha m_0^2\left(1-\theta\right)P\left(B_R\right)\ge C_{\alpha,R}\left(1-\theta\right)|B_R|$. Moreover, we obtain
\[
 -\alpha\int_{\partial\Omega}v^2\,\mathrm{d}S-I\left(\Omega\right)\ge C_{\alpha,R}\left(|B_R|-|\Omega|\right).
\]
The right-hand side is nonnegative by the isoperimetric inequality
and $P\left(\Omega\right)=P\left(B_R\right)$. Since
$0<\int_\Omega v^2\,\mathrm{d}x\le |\Omega|$, the variational principle yields
\begin{align*}
 \lambda_1^{\alpha}\left(B_R\right)-\lambda_1^{\alpha}\left(\Omega\right)
 &\ge -k^2-
 \frac{\displaystyle\int_\Omega|\nabla v|^2\,\mathrm{d}x+
       \alpha\int_{\partial\Omega}v^2\,\mathrm{d}S}
      {\displaystyle\int_\Omega v^2\,\mathrm{d}x}\\
 &=\frac{\displaystyle -\alpha\int_{\partial\Omega}v^2\,\mathrm{d}S-I\left(\Omega\right)}
         {\displaystyle\int_\Omega v^2\,\mathrm{d}x}
 \ge C_{\alpha,R}\left(\frac{|B_R|}{|\Omega|}-1\right).
\end{align*}
Substituting~\eqref{eq:tr-c} gives the stated quantitative bound.

If $\lambda_1^{\alpha}\left(B_R\right)=\lambda_1^{\alpha}\left(\Omega\right)$, we get $|\Omega|=|B_R|$.
The equality case of the isoperimetric inequality gives
$|\Omega\mathbin{\triangle}\left(x_0+B_R\right)|=0$ for some $x_0$. If the two open sets are equal almost everywhere, their closures coincide. Every Lipschitz open set $U$ satisfies
$U=\operatorname{int}(\overline{U})$. Hence $
\Omega
=\operatorname{int}(\overline{\Omega})
=\operatorname{int}(\overline{x_0+B_R})
=x_0+B_R
$. The converse follows from translation invariance.
\end{proof}

{
We now extend Theorem~\ref{thm:main} to sets of finite perimeter and show that every maximiser under the constraint $P(E)\le c$ satisfies $P(E)=c$. For a measurable set $E$ of finite perimeter with $0<|E|<\infty$,
we use the relaxed Robin value of \cite[equation~(4.3)]{BFNT},
\[
 \widetilde\lambda_1^\alpha(E)
 =\inf_{\substack{w\in H^1(\mathbb R^d)\\ w|_E \neq 0}}
 \frac{\displaystyle\int_E |\nabla w|^2\,\mathrm dx
       +\alpha\int_{\partial^*E} w^2\,\mathrm d\mathcal H^{d-1}}
      {\displaystyle\int_E w^2\,\mathrm dx},
\]
where the boundary integral uses the Sobolev representative of $w$.
On bounded Lipschitz open sets this coincides with the usual first Robin
eigenvalue.

\begin{corollary}\label{cor:relaxed-perimeter}
Let $d\ge2$, $\alpha<0$, and let $E\subset\mathbb R^d$ have finite
perimeter and $0<|E|<\infty$. Choose $R$ so that $P(B_R)=P(E)$,
and let $k$ and $u$ be as in Theorem~\ref{thm:main}. Then
\[
 \lambda_1^\alpha(B_R)-\widetilde\lambda_1^\alpha(E)
 \ge (k^2-\alpha^2)u(0)^2
       \left(\frac{|B_R|}{|E|}-1\right).
\]
For each $c>0$, the ball of perimeter $c$ uniquely maximises
$\widetilde\lambda_1^\alpha(E)$ under the constraint $P(E)\le c$,
up to translations and sets of measure zero. In particular, every
maximiser satisfies $P(E)=c$.
\end{corollary}

\begin{proof}
The estimate is immediate if $\widetilde\lambda_1^\alpha(E)=-\infty$.
Otherwise, choose $A>0$ such that $\widetilde{\lambda}_1^\alpha(E)>-A$.
By \cite[Lemma~4.1]{BFNT}, $E$ coincides up to a set of measure zero
with a finite union of bounded sets of finite perimeter.
We take this bounded union as the representative of $E$. By \cite[Theorem~2.18]{FM}, its strictly outward minimising hull
$E^*$ is a bounded open maximal volume solution of the least area
problem with obstacle $E$. Set $\delta(x)=\operatorname{dist}(x,(E^*)^c)$
and $v=u((R-\delta)_+)$. Multiplying $v$ by a smooth compactly
supported cutoff equal to 1 near $\overline{E^*}$ gives an admissible
test function with the same integrals on $E$ and $\partial^*E$,
since $|E\setminus E^*|=0$ and $\partial^*E\subseteq\overline{E^*}$. For example, choose $L>0$ such that $\overline{E^*}\subset B_L(0)$
and take $\eta\in C_c^\infty(B_{2L}(0))$ with $0\le\eta\le1$ and
$\eta\equiv1$ on $B_L(0)$. Then $\widetilde v=\eta v$ belongs to
$H^1(\mathbb R^d)$ and is an admissible
test function.

For $Z=1-v^2+v^2\mathbf 1_E$, the product rule and the representation
of $D\mathbf 1_E$ on $\partial^*E$ give
\[
 |DZ|(\mathbb R^d)
 =\int_{E^*\setminus E}|\nabla(v^2)|\,\mathrm dx
  +\int_{\partial^*E}v^2\,\mathrm d\mathcal H^{d-1}.
\]
For $0<s<1$, the set $\{Z>s\}$ contains $E$ up to a null set and
has perimeter at least $P(E^*)$ for almost every such $s$. For
$1-u(0)^2<s<1$ it equals $E$ up to a null set. The argument of
Lemma~\ref{lem:tr-weight} thus gives the same boundary estimate on
$\partial^*E$. Proposition~\ref{prop:inner} applies to the hull $E^*$,
so the estimate~\eqref{eq:tr-hullenergy} and the
calculation~\eqref{eq:tr-loss} give the stated deficit exactly as in
the proof of Theorem~\ref{thm:main}.

Finally, let $P(E)\le c=P(B_{R_c})$. Since $R\le R_c$, we have
\[
 \widetilde\lambda_1^\alpha(E)\le\lambda_1^\alpha(B_R)
 \le\lambda_1^\alpha(B_{R_c}).
\]
If $P(E)<c$, then $R<R_c$ and the second inequality is strict by \cite[Theorem~5]{AFK}.
If $P(E)=c$ and $E$ differs from every translate of $B_{R_c}$ by
a set of positive measure, then the first inequality is strict.
Thus every maximiser satisfies $P(E)=c$, and $B_{R_c}$ is the unique
maximiser up to translation and modification on a set of measure zero.
\end{proof}
}

\bigskip
\noindent\textbf{Conflict of interest and data availability statements.}
\par\medskip
\indent The author declare no conflict of interest.
This article presents theoretical mathematical results.
No datasets were generated or analyzed, so data sharing is not applicable.

\bigskip
\noindent\textbf{Declaration of AI use.}
\par\medskip
\indent During the preparation of this manuscript, the author used ChatGPT and Doubao to improve the language and grammar, to discuss proof strategies, and to assist in checking some calculations. The author reviewed
and verified the mathematical arguments and takes full responsibility
for the content of the manuscript.

\end{document}